\documentclass[11pt,a4paper]{article}

\usepackage[T1]{fontenc}
\usepackage[utf8]{inputenc}
\usepackage[english]{babel}
\usepackage{csquotes}
\usepackage{lmodern}
\usepackage{microtype}
\usepackage{amsmath,amssymb,amsthm,mathtools}
\usepackage[a4paper,margin=30mm]{geometry}
\usepackage[hidelinks]{hyperref}
\usepackage{xcolor}
\usepackage{authblk}

\usepackage{comment}

\theoremstyle{plain}
\newtheorem{theorem}{Theorem}[section]
\newtheorem{lemma}[theorem]{Lemma}

\newtheorem{remark}[theorem]{Remark}
\newcommand{\E}{\mathbb{E}}
\newcommand{\R}{\mathbb{R}}
\newcommand{\C}{\mathbb{C}}
\newcommand{\ac}{\mathrm{ac}}
\newcommand{\pp}{\mathrm{pp}}
\newcommand{\scpart}{\mathrm{sc}}

\newcommand{\nc}{\normalcolor}

\usepackage[
    backend=biber,
    style=numeric,
    sorting=nyt
]{biblatex}

\title{Sharp threshold for the emergence of absolutely continuous spectrum in Galton-Watson trees}
\author[1]{Eleonora Bordiga}
\author[2]{Giorgio Cipolloni}
\author[2]{Michele Salvi}
\affil[1]{IMT School for Advanced Studies Lucca\\
Piazza San Francesco 19, 55100 Lucca, Italy\\
\texttt{eleonora.bordiga@imtlucca.it}}
\affil[2]{University of Rome Tor Vergata\\
 Via della Ricerca Scientifica, 1, 00133 Roma, Italy\\
\texttt{cipolloni@axp.mat.uniroma2.it, salvi@axp.mat.uniroma2.it}}
\date{}

\begin{document}
\maketitle
\vspace{-2.5em}

\begin{abstract}
We consider the averaged spectral measure $\bar{\mu}$ of the adjacency operator of
Galton--Watson trees with offspring distribution of finite mean $c$.
For $c>1$, we show that $\bar{\mu}$ has an absolutely continuous component with   strictly positive density almost
everywhere on $[-2\sqrt{M},2\sqrt{M}]$, where $M$ is the
maximum of the support of the offspring distribution,
and on the whole real line in the unbounded-support case.
Our result settles
several questions arising from \cite{ArrasBordenave2023, bordenave2015,bordenave-lelarge-salez2011,  CosteSalez2021} about the emergence of an absolutely continuous component, its support and the relation with its non-averaged counterpart.
\end{abstract}

\section{Introduction and main result}

Let $p_o=(p_{o,k})_{k\geq0}$ and $p=(p_k)_{k\geq0}$
be two probability distributions on $\mathbb N_0$.
We consider the Galton-Watson tree $T$ generated by the
branching process where the root $o$ has offspring
distribution $p_o$, while every other vertex independently
has offspring distribution $p$.
Throughout the paper, we only assume that $p_o\neq\delta_0$
and that $p$ has finite mean $c=\sum_{k\geq0}kp_k.$

Let $\ell^2(T)$ be the Hilbert space of square-summable
functions on the vertex set of $T$.
The adjacency operator $A=A(T)$ is defined on the dense
subspace of finitely supported functions $\ell_c^2(T)$ by
\begin{equation*}\label{eq:adjacency}
    (A\psi)(x)=\sum_{y\sim x}\psi(y),
    \qquad \psi\in\ell_c^2(T),
\end{equation*}
where $y\sim x$ means that $y$ and $x$ are neighbours in $T$.
Under the finite-mean assumption on $p$, the operator $A$
is almost surely essentially self-adjoint, for any
offspring distribution $p_o$ at the root
(see  \cite[Theorem~2.2 and Corollary~2.3]{salez2011}). 

By the spectral theorem for self-adjoint operators, there exists a unique probability
measure $\mu_T$ on $\R$ such that
\begin{equation*}\label{eq:root-measure}
    \langle\delta_o,\varphi(A)\delta_o\rangle
    =\int_\R\varphi(\lambda)\,\mathrm{d}\mu_T(\lambda)
\end{equation*}
for every bounded continuous function
$\varphi$,  where $\delta_o$ denotes the
unit vector supported at the root.
We call $\mu_T$ the \emph{spectral measure at the root}, which depends on the realization of the tree and is therefore random. We also define the (deterministic) \emph{averaged spectral measure} by
\begin{equation*}\label{eq:average-measure}
    \bar\mu(B)=\E[\mu_T(B)],
    \qquad B\subseteq\R\text{ Borel}.
\end{equation*}
Our main result concerns the absolutely continuous
component $\bar\mu_{\ac}$ of $\bar\mu$.

\begin{theorem}\label{thm:gw}
Assume $c>1$.
If $p$ has bounded support, then $\bar\mu_{\ac}$ has strictly positive density almost everywhere in the interval $[-2\sqrt M,2\sqrt M]$, where $M$ is the largest integer such that $p_M>0$. If $p$ has unbounded support, then $\bar\mu_{\ac}$ has strictly \nc positive density almost everywhere in
    $\mathbb R$.
\end{theorem}

As better detailed below, Theorem~\ref{thm:gw} solves the problem arose from the work of Arras and Bordenave \cite{ArrasBordenave2023} of finding a sharp criterion for the emergence of an absolutely continuous component for $\overline \mu$. For the unimodular trees considered in \cite{ArrasBordenave2023}, Theorem~\ref{thm:gw} identifies the exact support of $\bar{\mu}_{\ac}$ in the supercritical regime, answering the corresponding part of Problem 1 in Coste and Salez \cite{CosteSalez2021}.
Furthermore, in combination with the recent result of Becker and Oltman \cite{BeckerOltman2026}, Theorem \ref{thm:gw} shows that, in binomial Galton-Watson trees, the thresholds for the emergence of an absolutely continuous component in $\mu_T$ and $\overline \mu$ are different, settling a question raised by Bordenave \cite{bordenave2015}. Finally, Bordenave, Lelarge and Salez \cite{bordenave-lelarge-salez2011} asked whether $\bar\mu_{\ac}=0$ for
every $0<c\le e$ in the Poisson case. Theorem~\ref{thm:gw} gives a
negative answer, since $\bar\mu_{\ac}\ne 0$ throughout the regime
$1<c\leq e$.

\begin{remark}
Let $N_0$ denote the number of offspring for $p_0$. If $N_0\le 2M$ almost surely, then $\mathrm{supp}(\bar \mu)=[-2\sqrt{M},2\sqrt{M}]$, and Theorem~\ref{thm:gw} shows the optimal $\mathrm{supp}(\bar \mu_{\ac})=\mathrm{supp}(\bar \mu)$. This covers classical and unimodular Galton-Watson trees. For choices of $p$ and $p_0$ with $\mathbb{P}(N_0>2M)>0$, the support of $\bar \mu_{\ac}$ extends beyond this interval. This can be proved by adapting our methods, but we refrain from doing so for brevity and clarity of presentation.
\end{remark}

\paragraph*{Galton--Watson trees and sparse random graphs.}
Our framework encompasses several well-studied models,
including classical and unimodular Galton--Watson trees.
The classical case corresponds to $p_o=p$.
A \emph{unimodular Galton--Watson tree} with degree
distribution $p_o$ of finite positive mean $c_o$ is instead
obtained by taking
\begin{equation}\label{eq:size-biased-distribution}
    p_k=\frac{(k+1)p_{o,k+1}}{c_o},
    \qquad k\geq0.
\end{equation}
In our setting, the distributions $p_o$ and $p$ need
not be equal or related as in equation \eqref{eq:size-biased-distribution}. Thus our finite-mean hypothesis on $p$ requires a finite second moment of $p_o$ in this subclass.

Recall that, except for the degenerate case $p=\delta_1$,
a classical Galton--Watson tree survives (i.e.~it has infinitely many vertices) with positive
probability if and only if $c>1$
(see \cite[Proposition~5.4]{LyonsPeres2016}).
The same criterion holds in our setting, since the
subtrees rooted at the offspring of the root are
classical Galton--Watson trees.
For $c\leq1$ and $p\ne \delta_1$\footnote{Throughout we assume that $p\ne\delta_1$, even if not stated explicitly.}, the tree is almost surely finite
and as a consequence both $\mu_T$ and $\bar\mu$ are purely atomic \cite[Section~1.3]{BordenaveSenVirag2017}.
Theorem~\ref{thm:gw} therefore identifies $c=1$ as the sharp threshold for the emergence of an absolutely continuous component in $\bar\mu$.

Galton--Watson trees play a central role in the study of
sparse random graphs, as they arise naturally as local
weak limits in the sense of Benjamini and Schramm
\cite{BenjaminiSchramm2001}.
Examples include the sparse Erd\H{o}s--R\'enyi random graph
$G(n,c/n)$ \cite{vanderHofstad2024}, the uniform random
graph $G(n,m)$ with $2m/n\to c$ \cite{BordenaveCaputo2015},
and bond percolation on the hypercube with retention
probability $c/n$ \cite{BordenaveSenVirag2017},
which all converge locally weakly to a Galton--Watson
tree with $p_o=p=\operatorname{Poisson}(c)$.
More generally, under suitable assumptions, inhomogeneous
random graphs converge locally to multi-type
Galton--Watson trees \cite{vanderHofstad2024}, while the configuration model
converges locally to a unimodular Galton--Watson tree
\cite{vanderHofstad2024}.

The interest in the spectral properties of unimodular Galton--Watson trees comes in particular from the work of Bordenave and Lelarge
\cite{BordenaveLelarge2010}, who established that, under
suitable assumptions, the empirical spectral distribution
of a sequence of sparse random graphs converges to the
averaged spectral measure of its local weak limit.
For background on sparse random graphs, local weak
convergence, and their spectral applications, we refer
to~\cite{Bordenave2016, Bordenave2026, Salez2019}.

\paragraph*{Spectral decomposition and phase transitions.}
Our main result is part of a broader effort to understand
the spectral type of random graphs.
Recall that any finite measure $\mu$ on $\R$ admits
a unique decomposition
\[
    \mu=\mu_{\pp}+\mu_{\scpart}+\mu_{\ac},
\]
where the three terms are its pure point, singular
continuous, and absolutely continuous components,
respectively.
The first term is a countable sum of atoms. The second one is nonatomic and singular with respect to Lebesgue measure.
The third one has a density with respect to Lebesgue measure.

In the setting of random rooted graphs,
two natural questions arise: which of these
components occur in $\bar\mu$, and which
in $\mu_T$? For Galton--Watson trees, both measures are purely atomic
(almost surely for $\mu_T$) in the subcritical and critical regimes $c\leq1$.
The spectral picture in the supercritical regime is
much richer. While considerable progress has been made
in understanding the pure point component for any $c$, 
the understanding of the continuous component for $c>1$ has been more challenging.

Bordenave, Sen, and Vir\'ag \cite{BordenaveSenVirag2017}
showed that, for unimodular Galton--Watson trees with
$p_o\neq\delta_2$, $\bar\mu$ has a nontrivial continuous
component if and only if $c>1$.
Their result, however, does not distinguish between the
absolutely continuous and singular continuous components nor gives specific information about their support.
Arras and Bordenave \cite{ArrasBordenave2023}
established that, for Poisson and binomial unimodular
Galton--Watson trees, $\bar\mu$ has a nontrivial
absolutely continuous component for $c>c_1$, for
some $c_1\geq1$. Our Theorem~\ref{thm:gw} settles the question of finding the optimal value for $c_1$, establishing the sharp threshold~$c_1=1$.

A further question concerns the relation between the thresholds for the emergence of absolutely continuous components in $\bar\mu$ and $\mu_T$. 
For the same Poisson and binomial models, Arras and Bordenave \cite{ArrasBordenave2023}
also proved that, conditioned on survival, $\mu_T$
almost surely has a nontrivial absolutely continuous
component for $c>c_2$, for some $c_2\geq c_1$.
More recently, Becker and Oltman
\cite{BeckerOltman2026} showed that in the binomial case,
corresponding to Bernoulli bond percolation
on regular trees, the absolutely continuous
spectrum is almost surely absent for
$1<c<1+\varepsilon$, for some $\varepsilon>0$.
Combined with their result, Theorem~\ref{thm:gw}
establishes that $c_1<c_2$ in the binomial case,
answering an open question raised by Bordenave
\cite{bordenave2015}.
In particular, we uncover an entire supercritical regime
in which $\bar\mu$ has a nontrivial absolutely
continuous component, while $\mu_T$ is almost
surely purely singular.

\paragraph*{Further related literature.}
We briefly review further results on the spectral
properties of Galton--Watson trees, see also
\cite{Bordenave2026} for a recent overview.
The pure point component of $\bar\mu$ has been
extensively studied. Early investigations by Bauer and Golinelli
\cite{BauerGolinelli2001A,BauerGolinelli2001B}
revealed the presence of infinitely many atoms for
Poisson--Galton--Watson trees and anticipated several
subsequent results.
An explicit formula for the spectral mass at zero
for unimodular Galton--Watson trees was obtained by Bordenave, Lelarge and Salez \cite{bordenave-lelarge-salez2011}.
A complete characterization of the atoms in the
Poisson case was established by Salez \cite{Salez2015}:
they are precisely the totally real algebraic integers.
More generally, the locations and masses of spectral
atoms for unimodular random trees were investigated by the author 
in \cite{Salez2020}.
Another line of research concerns the emergence of
so-called \emph{extended states} at zero.
In \cite{CosteSalez2021}, Coste and Salez identified $c=e$
as the corresponding transition threshold for
Poisson--Galton--Watson trees and obtained more general
criteria for unimodular Galton--Watson trees.

\paragraph*{Structure of the proof.}
We describe the structure of the rest of the paper, giving heuristics on the proof of Theorem~\ref{thm:gw}. In a nutshell, the key novelty of our approach is the following. Let $\nu$ be the law of the boundary value of the diagonal resolvent of $A$ at the root, conditional on survival of the tree $T$. We use information on the support and the stationarity of $\nu$ to obtain decay bounds for its Fourier transform. This, in turn, will give a strictly positive lower bound on the density of $\bar\mu_{\ac}$.

\begin{itemize}
    \item In Section~\ref{sec:stiltjes} we introduce the
Stieltjes transforms $s_T$ and $\bar s$ of the measures
$\mu_T$ and $\bar\mu$, respectively, and recall some of
their basic properties. In particular, the Stieltjes
inversion formula \eqref{eq:density_formula} expresses,
for almost every energy $E$, the density $\rho$ of
$\bar\mu_{\ac}$ in terms of the imaginary part of the
boundary value of $\bar s$ at $E$, defined as
\[
    \bar s(E+i0)
    \coloneqq \lim_{\eta\downarrow0}\bar s(E+i\eta).
\]
In Lemma \ref{lem:fractional-moment} we give some preliminary results on the fractional moments of $s_T$ at the boundary.
    \item Since our goal is to prove that $\rho(E)>0$ for almost every energy $E\in [-2\sqrt{M},2\sqrt{M}]$, in Section~\ref{sec:good}
we restrict our analysis to a set of energies of full Lebesgue measure 
satisfying certain properties that will be useful throughout
the proof. We call these energies \emph{good}. We exclude, for example, algebraic numbers to ensure that the boundary Stieltjes transform of finite trees are finite and real. 
 In Lemma \ref{lem:boundary-dichotomy} we establish a dichotomy: for a good energy $E$, we let $W=W(E)$ be the random variable distributed as the boundary value $ s_T(E+i0)$ conditioned on $T$ being infinite. Then, we show that either $W$ is real almost surely, or $W$ has positive imaginary part almost surely. The analysis is based on the recursion formula  \eqref{eq:conditional-recursion} obtained via the Schur complement. When $W$ has almost surely a positive imaginary part, it is straightforward to see that $\rho$ is strictly positive, so that we are left to analyze good energies for which $W$ is almost surely real.
\item For the remaining energies, let $\nu$ be the law of $W$. The scope of Section~\ref{sec:realba} is to prove some regularity of the Fourier transform of $\nu$. The key technical result to achieve a polynomial decay with rate $\beta>0$ of the Fourier transform of (a compactly supported localization of) $\nu$ comes from \cite{li2022}. The theorem requires three conditions. First of all, $\nu$ has to be stationary under the projective action of random matrices with law $\kappa$ on $SL_2(\mathbb R)$
(see \eqref{eq:stationarity}). Stationarity is a straightforward consequence of the recursion formula for $W$. Secondly, $\kappa$ must admit some finite fractional moments (see Lemma \ref{lem:matrix-moment}). Finally, one must show that the subgroup generated by the support of $\kappa$ is Zariski dense in $SL_2(\mathbb R)$.  This is achieved in two steps: first we show that $\nu$ has full support (see Lemma \ref{lem:full_support}) and then leverage this result in Lemma \ref{lem:matrix-generation} to show that the support of $\kappa$ generates the whole of $SL_2(\mathbb R)$. At the end of Section~\ref{sec:realba}, we combine the Fourier decay of a localization of $\nu$ with the recursive structure of the Stieltjes transform to show that $\nu$ itself dominates a measure with a nonzero continuous density (Lemma~\ref{lem:ac-minorant}).

\item In Section~\ref{sec:averaging} we conclude the proof
    of Theorem~\ref{thm:gw} using spectral averaging.
    The main idea is to introduce a rank-one perturbation
    of the adjacency operator and average the corresponding
    spectral measures over the perturbation parameter in
    an interval $[-h,h]$. This yields a family of absolutely
    continuous measures $\bar\mu_h$, which converge weakly
    to $\bar\mu$ as $h\downarrow0$ (Lemma~\ref{lem:spectral-averaging}).
    By combining the recursion formula for the Stieltjes
    transform with the continuous density minorant of
    $\nu$ obtained in Lemma~\ref{lem:ac-minorant},
    we show that the densities of $\bar\mu_h$ admit
    a strictly positive lower bound in the limit (Lemma~\ref{lem:real-alternative-positivity}).
    This allows us to establish the desired positivity
    of $\rho$.
\end{itemize}

To keep the presentation simple, we will present the proof of Theorem~\ref{thm:gw} only when the root and the offspring have the same distribution $p$. The extension to the case of a root with a different distribution is straightforward; we omit the details for brevity.

\section{Preliminaries on the Stieltjes transform}\label{sec:stiltjes}

The proof of the existence of a strictly positive
density for $\bar{\mu}$ relies on the study of the
resolvent of $A$. For $z \in \mathbb{C}_+ \coloneqq
\{z \in \mathbb{C} : \operatorname{Im} z > 0\}$,
the resolvent $(A-zI)^{-1}$  is well-defined (throughout the rest of the paper we will omit the identity matrix $I$).
We define the \emph{Stieltjes transform} of $\mu_T$ to be the function $s_T:\mathbb C_+\to\mathbb C_+$ such that  
\begin{equation}\label{eq:Stieltjes_transform}
s_T(z) \coloneqq
\left\langle \delta_o,
(A-z)^{-1}\delta_o \right\rangle=\int_\mathbb{R} \frac{d\mu_T(\lambda)}{\lambda-z}. 
\end{equation}
Let $N$ denote the random number of offspring of the root,
and let $T_1,\ldots,T_N$ be the corresponding subtrees. Removing the root separates the tree into these subtrees. The Schur complement
formula therefore gives (see e.g. \cite[Proposition 4]{bordenave-lelarge-salez2011})
\begin{equation}
    s_T(z)
    =-\left(z+\sum_{j=1}^{N}s_{T_j}(z)\right)^{-1},
    \qquad z\in\mathbb C_+.
    \label{eq:green-recursion}
\end{equation}

We also introduce the Stieltjes transform of the average measure
$\bar{\mu}$ by
\begin{equation*}
\bar s(z) \coloneqq
\mathbb E[s_T(z)]
= \int_{\mathbb R}
\frac{d\bar\mu(\lambda)}{\lambda-z}.
\end{equation*}

\paragraph*{Density formula and boundary values.}
The link between the absolute continuous part of $\bar{\mu}$
and its Stieltjes transform follows from the Stieltjes inversion formula. Indeed, the density $\rho:=d\bar{\mu}_{ac}/dE$ satisfies
\begin{equation}\label{eq:density_formula}
    \rho(E)
    = \frac{1}{\pi}
\lim_{\eta \downarrow 0}
        \operatorname{Im}\bar{s}(E+i\eta), \quad \text{for a.e.~$E$}.
\end{equation}
Infinite boundary values may exist and
can be caused, for example, by both atoms
and a singular continuous part in $\bar{\mu}$. 
However, the existence and finiteness of boundary
values at almost every real energy is ensured by the theory of
Herglotz functions, i.e.\,, holomorfic on $\C_+$ with positive imaginary part (see e.g. \cite[Theorem 3.23 and Corollary 3.25]{teschl2009}). The Stieltjes transform of a probability measure belongs to this family. 
We now show that almost every boundary value has some finite fractional moments.

\begin{lemma}[Fractional moments of boundary Stieltjes transforms]
\label{lem:fractional-moment}
Let $\mu$ be a random probability measure and $s$ its Stieltjes transform. Then, for every $b \in (0,1)$,
\[
    \mathbb E|s(E+i0)|^b<\infty
\]
for Lebesgue-almost every $E\in\mathbb R$.
\end{lemma}
\begin{proof}
Fix $b\in(0,1)$. By
\cite[Proposition B.1(3)]{AizenmanSimsWarzel2006},
for every $\alpha<\beta$ there exists a constant
$C= C_{\alpha,\beta,b}<\infty$
such that, for every $\eta>0$,
\[
    \int_\alpha^\beta |s(E+i\eta)|^b\,dE
    \le C.
\]
The claim follows by taking the limit $\eta\to0$ and then the expectation.
\end{proof}

\section{A set of good energies}\label{sec:good}
Let $I_p=\R$ if $p$ has unbounded support and
$I_p=(-2\sqrt M,2\sqrt M)$ if $p$ has bounded support,
where $M=\max\{n:p_n>0\}$ in the latter case.
Our goal is to prove that the density $\rho$ of the
absolutely continuous part of $\bar{\mu}$ is strictly
positive for Lebesgue-almost every energy in $I_p$.
We may therefore exclude a set of Lebesgue zero measure
of exceptional energies from our analysis.

Fix $b \in (0,1)$, e.g.\,, $b=1/2$. 
We define the set of \emph{good energies} $\mathcal E \subset \R$ as the set of real numbers $E$ satisfying:
\begin{enumerate}
   \item The boundary value $s_T(E+i0)$ exists and
    is finite almost surely.

    \item The fractional $b$-th absolute moment is finite: $\mathbb{E}|s_T(E+i0)|^b<\infty$.

     \item The boundary value $\bar s(E+i0)$
    exists and is finite, and the density
    formula in (\ref{eq:density_formula}) holds.
    
    \item $E$ is trascendental\footnote{A transcendental number is a real or complex number that is not the root of any non-zero polynomial equation with rational (or integer) coefficients. This condition excludes the eigenvalues of all finite trees, since their adjacency matrices have characteristic
polynomials with integer coefficients.}.
\end{enumerate}
From the results mentioned in Section \ref{sec:stiltjes}, the set $\mathcal E$ has full Lebesgue measure.

From now on we will only deal with good energies
$E\in\mathcal E\cap I_p$. We now show that the Green function recursion \eqref{eq:green-recursion},
originally established for $z\in\mathbb C_+$,
extends to boundary values at every good energy.
Fix $E\in\mathcal E$.  Notice that
the subtrees $T_1,\ldots,T_N$ have the same
Galton--Watson law as $T$, and all their boundary Green functions exist
and are finite simultaneously, almost surely. 
Thus, taking $\eta\downarrow0$, we obtain
\begin{equation}
    s_T(E+i0)
    \left(
        E+\sum_{j=1}^{N}s_{T_j}(E+i0)
    \right)=-1
    \qquad\text{almost surely}.
    \label{eq:boundary-recursion}
\end{equation}
Both factors are finite and hence nonzero.
Therefore, the reciprocal form of the recursion
also holds at every good energy, almost surely.

\subsection{A dichotomy for real spectral parameters}

The goal of this section is to study the imaginary
part of $s_T(E+i0)$. 
For a good energy $E$,
\[
    \operatorname{Im}s_T(E+i0)
    =\lim_{\eta\downarrow0}
    \int_{\mathbb R}
    \frac{\eta}{(\lambda-E)^2+\eta^2}
    \,d\mu_T(\lambda).
\]
If $T$ is finite, we have $\operatorname{Im}s_T(E+i0)=0$ for any good $E$. 
For infinite trees, however, the imaginary
part may be strictly positive. We therefore
study the boundary Stieltjes transform
conditional on survival of $T$, since this would imply positivity of the absolutely continuous density.

Let
\[
    s=\mathbb P(T\text{ is infinite})
\]
be the survival probability of the
Galton--Watson tree. In the supercritical
case $c>1$, we have $s>0$.
 Fix $E\in\mathcal E$ and let (here $\overset{d}{=}$ denotes equality in distribution)
\begin{equation}\label{eq:W-definition}
    W=W(E)\overset{d}{=}
    (s_T(E+i0)\mid T\text{ infinite})
\end{equation}
and, for $s<1$ (if $s=1$ then $F=0$),
\[
    F\overset{d}{=}
    (s_T(E+i0)\mid T\text{ finite}).
\]
By the recursion equation     \eqref{eq:boundary-recursion}, we can write 
\begin{equation}\label{eq:conditional-recursion}
    W\overset{d}{=}
    -\left(E+\sum_{i=1}^JF_i+\sum_{j=1}^{K}W_j\right)^{-1}.
\end{equation}
Here $J$ denotes the number of offspring of the root that generate a finite subtree and $K$ is the number of offspring that generate an infinite subtree, so that $N=K+J$. The distribution of the couple $(J,K)$ is understood to be conditional on the event that $T$ is infinite (in particular, $K\geq 1$). Conditional on $(K,J)$, $F_1,\dots,F_J$ are i.i.d.~copies of $F$ and $W_1,\dots,W_K$ are i.i.d.~copies of $W$ (independent of the $F_i$'s).  
Notice that, since good energies lie outside the
spectrum of every finite tree, the $F_i$'s are
 almost surely real.

We now show that, conditional on survival, the boundary Stieltjes transform is real almost surely or it has a positive imaginary part almost surely.

\begin{lemma}[Boundary dichotomy]
\label{lem:boundary-dichotomy}
For every good energy $E$,
\[
    \mathbb P(\operatorname{Im}W=0)\in\{0,1\}.
\]
\end{lemma}

\begin{proof}
Conditional on $N=n$, each child subtree
survives independently with probability $s$.
This implies that $K\mid\{N=n\}$, where $K$ denotes the number of infinite trees, has a binomial
distribution with parameters $n$ and $s$. We thus have $\mathbb E[K\mid N=n]=ns$, and
\[
    \mathbb E[K]
    =\mathbb E[\mathbb E[K\mid N]]
    =s\mathbb E[N]
    =sc.
\]
On the other hand, we have
\[
    \mathbb E[K]
    =s\,\mathbb E[K\mid T\text{ infinite}].
\]
Combining these two relations we obtain
\begin{equation}\label{eq:conditional-K-mean}
    \mathbb E[K\mid T\text{ infinite}]
    =c>1.
\end{equation}
Since $K\geq1$ conditional on survival,
this implies
\begin{equation}\label{eq:multiple-infinite-children}
    \mathbb P(K\geq2\mid T\text{ infinite})>0.
\end{equation}

Taking the imaginary part in 
\eqref{eq:conditional-recursion} we obtain
\[
    \operatorname{Im}W
    \overset{d}{=}
    \frac{\sum_{j=1}^{K}\operatorname{Im}W_j}
    {\left|E+D+\sum_{j=1}^{K}W_j\right|^2},
\]
where we used that $D=\sum_{i=1}^JF_i$ is real. Set $u=\mathbb P(\operatorname{Im}W=0)$. Then, using that,
on the event $K=k$, the variables
$W_1,\ldots,W_k$ are independent
copies of $W$, we have
\begin{equation}
\label{eq:usefulid}
    u=\sum_{k\geq1}
    \mathbb P(K=k\mid T\text{ infinite})\,u^k.
\end{equation}
If $0<u<1$, then $u^K\leq u$, with strict
inequality on the positive probability event $K\geq2$.
However, this contradicts \eqref{eq:usefulid}, hence $u\in\{0,1\}$, concluding the proof.
\end{proof}

We point out that when $\mathbb P(\operatorname{Im}W=0)=0$ we have $\rho(E)>0$. In fact, in this case  $\operatorname{Im}W>0$ almost surely, and thus
\begin{equation}
\pi\rho(E)=\lim_{\eta\downarrow0}\mathbb E[\operatorname{Im}s_T(E+i\eta)]\geq \mathbb E[\operatorname{Im}s_T(E+i0)]=s\,\mathbb E[\operatorname{Im}W]>0.
    \label{eq:complex-alternative}
\end{equation}
This shows that it only remains to consider the energies where $W$ is real almost surely. 

\section{Fourier decay of the law of \texorpdfstring{$W$}{W}}\label{sec:realba}

Fix a good energy $E$ and suppose that $W$ is
real almost surely. Throughout this section, all distributions
and expectations involving the boundary recursion
are understood under the law conditional on survival of the underlying Galton-Watson tree $T$.
Let $\nu=\nu_E$ denote the
probability distribution of $W=W(E)$ on $\mathbb R$:
\[
    \nu=\mathcal L(W).
\]
The scope of this section is to study the Fourier decay 
of $\nu$. To this end, we will use a crucial Fourier-decay theorem from Li \cite{li2022}, which generalizes a result of Bourgain and Dyatlov \cite{BourgainDyatlov2017} (see also \cite{li2018decrease} for a detailed description of related literature).
The result concerns stationary measures for random matrices, drawn from $SL_2(\mathbb R)$ and  
acting on $\mathbb{RP}^1$. The use of regularity properties of stationary measures
in spectral theory has important precedents in the
study of random Schr\"odinger operators, notably in
Bourgain's work on the Anderson--Bernoulli model
\cite{Bourgain2012,Bourgain2014}. For related
expansion and spectral gap results see e.g.
\cite{BourgainGamburd2008,BourgainGamburd2012,
BourgainYehudayoff2013}.

To apply Li's theorem, we first rewrite
our boundary recursion in this framework. In particular we will regard $\nu$ as a probability measure
on the real projective line
$\mathbb{RP}^1\simeq\mathbb R\cup\{\infty\}$,
with no mass at infinity.

\subsection{Stationarity}

Recall from \eqref{eq:conditional-recursion} that,
conditional on survival, $K\geq1$.
Isolating the first infinite child gives
\begin{equation}\label{eq:stationary-recursion}
    W\overset{d}{=}-\frac{1}{W_1+X},
    \qquad
    X=E+D+\sum_{j=2}^{K}W_j,
\end{equation}
where $W_1$ has law $\nu$ and is independent of $X$.

 We now express this recursion in terms of
Möbius transformations.
 Recall that a \textit{Möbius transformation}
is the projective action of an invertible
real matrix
\[
    g=\begin{pmatrix}
        a & b\\
        c & d
    \end{pmatrix},
    \qquad ad-bc\neq0,
\]
given in affine coordinates by the fractional
linear map
\[
    g\cdot w=\frac{aw+b}{cw+d}.
\]
For each $x\in\mathbb R$, consider
\[
    g_x=
    \begin{pmatrix}
        0 & -1\\
        1 & x
    \end{pmatrix}
    \in SL_2(\mathbb R),
\]
whose projective action is
\begin{equation}\label{eq:Moebius}
    g_x\cdot w=-\frac{1}{w+x}.
\end{equation}
Replacing $x$ by the random variable $X$,
we obtain the random matrix $g_X$. Notice that actually only one entry of $g_X$ is random.
Thus \eqref{eq:stationary-recursion} becomes
\begin{equation}\label{eq:stationary-recursion2}
    W\overset{d}{=}g_X\cdot W_1.
\end{equation}
Let $\kappa=\kappa_E$ be the law of $g_X$
on $SL_2(\mathbb R)$:
 \[
    \kappa=\mathcal L(g_X).
\]
Since $W$ and $W_1$ have the same law $\nu$, from (\ref{eq:stationary-recursion2})
we obtain that $\nu$ is \textit{$\kappa$-stationary}, i.e.\,
\begin{equation}
    \nu
    =\int_{SL_2(\mathbb R)}
    g_*\nu\,d\kappa(g),
    \label{eq:stationarity}
\end{equation}
where $g_*\nu$ denotes the image of $\nu$ under $g$.

\subsection{Fourier decay}
For a finite measure $\sigma$ on $\mathbb R$,
we denote its Fourier transform by
\begin{equation*}
\widehat{\sigma}(\xi)
=\int_{\mathbb R}e^{-i\xi x}\,d\sigma(x).
\end{equation*}
We now use Li's Fourier-decay theorem
\cite[Theorem 1.5]{li2022} to establish
polynomial decay of the Fourier transform
of a localization of $\nu$.
Li's theorem is formulated on the real projective
line, whereas our argument requires Fourier decay
in the affine coordinate on $\mathbb R$.
Since this coordinate does not extend to a smooth
real-valued function on $\mathbb{RP}^1$,
we use the following localized form of the theorem.
Besides stationarity, which follows from \eqref{eq:stationarity}, its application requires a finite positive moment for the matrix law and Zariski density of the subgroup generated by its support. We shall verify these two hypotheses in the next subsection.

\begin{lemma}[Localized form of Li's Fourier-decay theorem]
\label{lem:li-fourier-decay}
Let $\kappa$ be a Borel probability measure on $SL_2(\mathbb R)$ and let $\nu$ be a probability measure on $\mathbb{RP}^1$. Assume that 
\begin{enumerate}
\item $\nu$ is $\kappa$-stationary.
\item $\kappa$ has a finite fractional moment.
\item The subgroup generated by $\operatorname{supp}\kappa$ is Zariski dense\footnote{We recall that the \textit{Zariski topology} on
$SL_2(\mathbb R)$ is the topology whose closed
sets are the common zero sets of families of
polynomials in the matrix entries, restricted
to $SL_2(\mathbb R)$.
A subgroup is \textit{Zariski dense} if its
closure in this topology is the whole group.} in $SL_2(\mathbb R)$.
\end{enumerate}
Then, for every $\chi\in C_c^\infty(\mathbb R)$ with
$0\leq\chi\leq1$, there exist constants $C<\infty$ and
$\beta>0$ such that
\begin{equation}\label{eq:localized-fourier-decay}
    |\widehat{\chi\nu}(\xi)|
    \leq C(1+|\xi|)^{-\beta},
    \qquad \xi\in\mathbb R.
\end{equation}
\end{lemma}

\begin{proof}
Choose $\eta\in C_c^\infty(\mathbb R)$
such that $\eta=1$ on a neighborhood of
$\operatorname{supp}\chi$, and for $x\in\mathbb R$ define $\phi(x)=-x\eta(x)$, with $\phi(\infty)=0$.
Since $\phi$ and $\chi$ are smooth and
compactly supported on $\mathbb R$, both
extend smoothly to $\mathbb{RP}^1$.
On $\operatorname{supp}\chi$, we have $\phi(x)=-x$ and $\phi'(x)=-1$.
In particular, $|\phi'|$ is bounded away
from zero on $\operatorname{supp}\chi$.
Moreover, since $\phi$ and $\chi$ are smooth
on the compact space $\mathbb{RP}^1$,
the $C^2$ norm of $\phi$ and the
Hölder seminorm of $\chi$ are finite.
We also have $\|\chi\|_\infty\leq1$
by assumption.
As these quantities are independent of the
Fourier frequency $\xi$, the conditions
of Li's theorem are satisfied for all
sufficiently large $\xi>0$.
Applying Li's theorem, we obtain
$\beta>0$ and $\xi_0>0$ such that
\[
    \left|
    \int_{\mathbb{RP}^1}
    e^{i\xi\phi(x)}\chi(x)\,d\nu(x)
    \right|
    \leq \xi^{-\beta},
    \qquad \xi\geq\xi_0.
\]
Since $\phi(x)=-x$ on
$\operatorname{supp}\chi$, the integral
is exactly the Fourier transform of
$\chi\nu$. Hence,
\[
    |\widehat{\chi\nu}(\xi)|
    \leq \xi^{-\beta},
    \qquad \xi\geq\xi_0.
\]
Since $\chi$ is real-valued, the same estimate holds for negative
frequencies.
For arbitrary $\xi\in\mathbb R$, we also
have 
\[
    |\widehat{\chi\nu}(\xi)|
    \leq\int_{\mathbb R}\chi(x)\,d\nu(x)
    \leq1,
\]
since $0\leq\chi\leq1$ and $\nu$ is a
probability measure.
Combining these two estimates, we have a $C<\infty$ such
that
\[
    |\widehat{\chi\nu}(\xi)|
    \leq C(1+|\xi|)^{-\beta},
    \qquad \xi\in\mathbb R.
\]
\end{proof}

\subsubsection{Verification of the hypotheses of Li's theorem}

We now verify the two remaining hypotheses of Lemma~\ref{lem:li-fourier-decay} on the matrix law $\kappa=\mathcal L(g_X)$. \\

\noindent\textbf{Finite moment of the matrix law.} The moment estimate follows from the fractional-moment bound of boundary values at good energies.

\begin{lemma}
\label{lem:matrix-moment}
There exists $b>0$ such that
\[
    \mathbb E\|g_X\|^b
    =\int_{SL_2(\mathbb R)}
    \|g\|^b\,d\kappa(g)<\infty,
\]
where $\|\cdot\|$ denotes the operator norm.
\end{lemma}

\begin{proof}
Fix $b\in(0,1)$ as in the definition of good
energies. Since $\|g_x\|\leq1+|x|$, we have
\[
    \mathbb E\|g_X\|^b
    \leq\mathbb E(1+|X|)^b
    \leq1+\mathbb E|X|^b,
\]
where the last inequality follows from
$|a_1+\cdots+a_n|^b
\leq\sum_{i=1}^n|a_i|^b$.
Thus it suffices to prove that
$\mathbb E|X|^b<\infty$.

Using the same inequality, we obtain
\[
    |X|^b
    \leq |E|^b+\sum_{i=1}^{J}|F_i|^b
        +\sum_{j=2}^{K}|W_j|^b.
\]
Taking expectations and using conditional
independence given $(K,J)$ yields
\[
    \mathbb E|X|^b
    \leq {} |E|^b
    +\mathbb E[J\mid T\text{ infinite}]
        \,\mathbb E|F|^b
    +\mathbb E[K-1\mid T\text{ infinite}]
        \,\mathbb E|W|^b.
\]
Here $\mathbb E|F|^b$ and $\mathbb E|W|^b$
are finite at good energies. Moreover, by
\eqref{eq:conditional-K-mean},
\[
    \mathbb E[K-1\mid T\text{ infinite}]
    =c-1<\infty,
\]
while $J\leq N$ implies
\[
    \mathbb E[J\mid T\text{ infinite}]
    \leq\frac{\mathbb E[N]}{s}
    =\frac{c}{s}<\infty.
\]
Consequently, $\mathbb E|X|^b<\infty$,
which completes the proof.
\end{proof}

\noindent\textbf{Full support and Zariski density.}
We now verify the last hypothesis of
Lemma~\ref{lem:li-fourier-decay}.
We first prove
that the stationary measure $\nu$ has full
support on the real projective line
$\mathbb{RP}^1$ (see Lemma~\ref{lem:full_support} below).  We then use this property to show that the
subgroup generated by $\operatorname{supp}\kappa$
is the whole $SL_2(\mathbb R)$ (see Lemma~\ref{lem:matrix-generation} below).

\begin{lemma}[Full projective support]
\label{lem:full_support} We have
\[
    \operatorname{supp}\nu=\mathbb{RP}^1.
\]
\end{lemma}

\begin{proof}
\par\smallskip
\noindent\textit{Step 1: Invariance of the support.}
Let $S=\operatorname{supp}\nu$. For every integer $n\geq1$ with $p_n>0$, define
\[
    F_n(w)=-\frac{1}{E+nw}.
\]
We now show that $F_n(S)\subseteq S$. Consider the event
\begin{equation}\label{eq:event_n_children}
    A_n=\{N=n,\ T_1,\ldots,T_n\text{ infinite}\}.
\end{equation}
Then, we have
\[
    \mathbb P(A_n\mid T\text{ infinite})
    =\frac{p_ns^n}{s}=p_ns^{n-1}>0.
\]
On $A_n$, the boundary recursion is 
\begin{equation}\label{eq:recursion_on_An}
W=-\frac{1}{E+W_1+\cdots+W_n},
\end{equation}
where $W_1,\ldots,W_n$ are independent with law $\nu$. 
We first show that $F_n(w)\in S$ for every
$w\in S\cap\mathbb R$. Fix such a $w$ and an open neighborhood $U$ of $F_n(w)$ in $\mathbb{RP}^1$. The map
\[
    (x_1,\ldots,x_n)\longmapsto
    -\frac{1}{E+x_1+\cdots+x_n}
\]
is continuous into $\mathbb{RP}^1$.
Since its value at $(w,\ldots,w)$ is $F_n(w)$,
we can choose an open interval $I$ containing
$w$ such that
\begin{equation*}
-\frac{1}{E+x_1+\cdots+x_n}\in U,
\qquad \text{for }x_1,\ldots,x_n\in I.
\end{equation*}
Since $w\in S$, we have $\nu(I)>0$.
Thus, on the event $A_n$, the recursion ensures that
$W\in U$ whenever $W_1,\ldots,W_n\in I$.

Therefore, using the independence $W_1,\dots,W_n$ conditional on $A_n$,
we obtain
\begin{equation*}
\begin{aligned}
\nu(U)
&=\mathbb P(W\in U\mid T\text{ infinite})\\
&\geq
\mathbb P(A_n,\ W_1,\ldots,W_n\in I
\mid T\text{ infinite})\\
&=\mathbb P(A_n\mid T\text{ infinite})
  \nu(I)^n\\
&=p_n s^{n-1}\nu(I)^n>0.
\end{aligned}
\end{equation*}
Since $U$ was arbitrary, we conclude that
$F_n(S\cap\mathbb R)\subseteq S$.
Finally, since $\nu(\mathbb R)=1$,
the set $S\cap\mathbb R$ is dense in $S$.
The map $F_n$ extends continuously to
$\mathbb{RP}^1$, with $F_n(\infty)=0$.
Since $S$ is closed, we conclude that
\begin{equation*}
F_n(S)\subseteq S.
\end{equation*}
\par\smallskip
\noindent\textit{Step 2: An irrational elliptic map.}
We now show that, for a suitable choice of $n$,
the map $F_n$ is conjugate to an irrational
rotation of $\mathbb{RP}^1$.
If $p$ has unbounded support, we can choose an integer
$n$ such that
\begin{equation*}
p_n>0,
\qquad n>\frac{E^2}{4}.
\end{equation*}
If $p$ has bounded support, we take $n=M$. Since
$E\in I_p$, $M>E^2/4$.
The projective transformation $F_n$ is represented
by the determinant-one matrix
\begin{equation*}
M_n=\frac{1}{\sqrt n}
\begin{pmatrix}
0 & -1\\
n & E
\end{pmatrix}
\in SL_2(\mathbb R).
\end{equation*}
By our choice of $n$, we also have
\begin{equation*}
|\operatorname{tr}M_n|
=\frac{|E|}{\sqrt n}<2.
\end{equation*}
Thus $M_n$ is elliptic  and hence conjugate
in $GL_2(\mathbb R)$ to a rotation by an
angle $\pm\theta$, where $\theta\in(0,\pi)$.
Its eigenvalues are $e^{\pm i\theta}$, so
comparing their sum with the trace gives
\begin{equation*}
2\cos\theta=\operatorname{tr}M_n
=\frac{E}{\sqrt n}.
\end{equation*}

It remains to show that $\theta/\pi$ is
irrational. Suppose, by contradiction, that
$\theta/\pi\in\mathbb Q$.
Then $e^{i\theta}$ is a root of unity and
therefore an algebraic number.
Since
\begin{equation*}
E=\sqrt n(e^{i\theta}+e^{-i\theta}),
\end{equation*}
it follows that $E$ is algebraic.
This contradicts the fact that $E$ is a
good energy, since all real algebraic
numbers were excluded.

\par\smallskip
\noindent\textit{Step 3: Full support.}
Since $F_n$ is conjugate to an irrational
rotation, every forward orbit of $F_n$ is
dense in $\mathbb{RP}^1$
(see, e.g.\,, \cite[Proposition 4.1.1]{HasselblattKatok2003}).
Choose $w\in S$. Since $F_n(S)\subseteq S$, the entire
forward orbit of $w$ is contained in $S$:
\begin{equation*}
F_n^k(w)\in S, \quad k\geq 0.
\end{equation*}
Since $S$ is closed, we obtain
\begin{equation*}
\mathbb{RP}^1
=\overline{\{F_n^k(w):k\geq 0\}}
\subseteq S.
\end{equation*}
Therefore $S=\mathbb{RP}^1$.
\end{proof}

Full projective support now implies that the random variable $X$ can take values in every nonempty open interval with positive probability. This gives the whole group-generation property.

\begin{lemma}[Generation of $SL_2(\mathbb R)$]
\label{lem:matrix-generation}
The subgroup generated by $\operatorname{supp}\kappa$ is $SL_2(\mathbb R)$. In particular, it is Zariski dense.
\end{lemma}

\begin{proof}
Choose an integer $n\geq2$ with $p_n>0$,
which exists since $c>1$.
On the event $A_n$ defined in
(\ref{eq:event_n_children}), we have
\begin{equation*}
X=E+W_2+\cdots+W_n,
\end{equation*}
where, conditionally on $A_n$, the variables
$W_2,\ldots,W_n$ are independent with law $\nu$.

Let $\lambda=\mathcal L(X)$, and fix a nonempty
open interval $I\subseteq\mathbb R$.
Choose $x\in I$ and an open interval $J$
containing $(x-E)/(n-1)$, sufficiently small
that
\begin{equation*}
E+(n-1)J\subseteq I.
\end{equation*}
On $A_n$, if $W_2,\ldots,W_n\in J$, then
$X\in I$. Hence, by conditional independence,
\begin{equation*}
\begin{aligned}
\lambda(I)
&\geq \mathbb P(A_n,\,
    W_2,\ldots,W_n\in J
    \mid T\text{ infinite})\\
&=\mathbb P(A_n\mid T\text{ infinite})
    \nu(J)^{n-1}\\
&=p_ns^{n-1}\nu(J)^{n-1}>0.
\end{aligned}
\end{equation*}
The last inequality follows from
Lemma \ref{lem:full_support}, since
$\nu(J)>0$.
As $I$ was arbitrary, we conclude that
\begin{equation*}
\operatorname{supp}\lambda=\mathbb R.
\end{equation*}
Therefore, $g_x\in\operatorname{supp}\kappa$
for every $x\in\mathbb R$.
Let $G$ be the subgroup generated by
$\operatorname{supp}\kappa$.
For any $x,y\in\mathbb R$,
\begin{equation*}
g_x^{-1}g_y=
\begin{pmatrix}
1 & y-x\\
0 & 1
\end{pmatrix}\in G.
\end{equation*}
Thus $G$ contains all upper unipotent matrices\footnote{We say that a matrix $A$ is unipotent if $A-I$ is nilpotent.}.
Since $g_0\in G$, it also contains all lower
unipotent matrices, as
\begin{equation*}
g_0
\begin{pmatrix}
1 & x\\
0 & 1
\end{pmatrix}
g_0^{-1}
=
\begin{pmatrix}
1 & 0\\
-x & 1
\end{pmatrix},
\qquad x\in\mathbb R.
\end{equation*}
Since upper and lower unipotent matrices
generate $SL_2(\mathbb R)$
(see \cite[Chapter XIII, \S 8,
Lemma 8.1]{Lang2002}), we conclude that
$G=SL_2(\mathbb R)$.
\end{proof}

The preceding lemmas, together with \eqref{eq:stationarity}, verify all the hypotheses of Lemma~\ref{lem:li-fourier-decay}. We can therefore apply its Fourier-decay estimate to compactly supported localizations of $\nu$.

\subsection{Absolute continuous minorant for $\nu$}
\label{sec:acspectrumconv}

For finite positive measures $\sigma$ and $\tau$ on $\mathbb R$, their  convolution is defined by
\begin{equation*}
    (\sigma*\tau)(B)
    =\int_{\mathbb R}\int_{\mathbb R}
    \mathbf 1_B(x+y)\,d\sigma(x)\,d\tau(y),
\end{equation*}
for every Borel set $B\subseteq\mathbb R$. In the following, by $\nu^{*\ell}$ we denote the convolution power of $\nu$, i.e. the convolution of $\ell$ copies of $\nu$.

We now combine the Fourier decay of a localization of
$\nu$ with the recursive structure of the Stieltjes
transform. By exploiting the regularizing effect of
convolution, we will show that $\nu$ itself dominates
a nonzero measure with a continuous density.

\begin{lemma}\label{lem:ac-minorant}
There exists a nonzero, bounded, uniformly continuous
function $a:\R\to[0,\infty)$ such that
\[
    \nu\geq a(x)\,dx.
\]
\end{lemma}

\begin{proof}
Choose an integer $n\geq2$ such that $p_n>0$,
which exists since $c>1$.
Conditionally on the event \(A_n\) defined in
\eqref{eq:event_n_children}, the sum in the right-hand side of
\eqref{eq:recursion_on_An} has law \(\nu^{*n}\), which satisfies
\begin{equation}\label{eq:no_mass_pole}
    \nu^{*n}(\{-E\})=0.
\end{equation}
Additionally, by \eqref{eq:recursion_on_An}, for every Borel set \(B\subseteq\R\), we have
\[
\nu(B)
\geq \mathbb P(W\in B,A_n\mid T\text{ infinite})
= b\,(g_E)_*(\nu^{*n})(B),
\]
where \(b\coloneqq\mathbb P(A_n\mid T\text{ infinite})
=p_ns^{n-1}>0\) and \((g_E)_*(\nu^{*n})\) denotes the image
of \(\nu^{*n}\) under the map \(g_E\)
defined in \eqref{eq:Moebius}.
Hence, we have
\begin{equation}\label{eq:ineq}
    \nu\geq b\,(g_E)_*(\nu^{*n}).
\end{equation}
By Lemma~\ref{lem:li-fourier-decay}, we can choose a nonzero compactly
supported positive measure
\(\sigma_0=\chi\nu\leq\nu\), with $0\le \chi\le 1$, such that, for some \(C<\infty\) and \(\beta>0\),
\[
|\widehat{\sigma_0}(\xi)|
\leq C(1+|\xi|)^{-\beta},
\qquad \xi\in\mathbb R.
\]
The idea of the remaining part of the proof is to combine the Fourier decay of
\(\sigma_0\) with the inequality \eqref{eq:ineq}
to construct a sequence of positive measures dominated by
\(\nu\), with progressively increasing Sobolev regularity.
The last measure in this sequence will belong to
\(H^1(\mathbb R)\) and will therefore have an integrable
Fourier transform, and thus a continuous density by Fourier
inversion.

For \(t\in\mathbb R\), we use the Sobolev norm

\[
\|\sigma\|_{H^t}^2
:=\int_{\mathbb R}
(1+|\xi|)^{2t}
|\widehat{\sigma}(\xi)|^2\,d\xi.
\]
We have \(|\widehat{\sigma_0}(\xi)|\leq\sigma_0(\R)<\infty\) for every
\(\xi\in\R\), since \(\sigma_0\) is a finite measure. Consequently,
\[
\|\sigma_0\|_{H^{-1}}^2
\leq \sigma_0(\R)^2
\int_\R(1+|\xi|)^{-2}\,d\xi
<\infty,
\]
i.e. \(\sigma_0\in H^{-1}(\R)\).
Choose an integer \(L\geq1\) sufficiently large that
$\delta:=2/L\leq(n-1)\beta.$
We will construct inductively a sequence of nonzero positive measures \((\sigma_j)_{j=0}^L\) satisfying

\[
\sigma_j\leq\nu,
\qquad
\sigma_j\in H^{-1+j\delta}(\mathbb R).
\]
Suppose that \(\sigma_j\) has been constructed for some \(j<L\), and set \(t=-1+j\delta\), and define the measure $\eta_j:=\sigma_j*\sigma_0^{*(n-1)}$.
Since both \(\sigma_j\) and \(\sigma_0\) are nonzero positive measures dominated by \(\nu\), the measure \(\eta_j\) is nonzero and satisfies $\eta_j\leq\nu^{*n}.$ By the Fourier decay of \(\sigma_0\) and our choice of $\delta$, we obtain
\[
\begin{aligned}
\|\eta_j\|_{H^{t+\delta}}^2
&=\int_{\mathbb R}
(1+|\xi|)^{2(t+\delta)}
|\widehat{\sigma_j}(\xi)|^2
|\widehat{\sigma_0}(\xi)|^{2(n-1)}
\,d\xi\\
&\leq C^{2(n-1)}
\int_{\mathbb R}
(1+|\xi|)^{2(t+\delta-(n-1)\beta)}
|\widehat{\sigma_j}(\xi)|^2\,d\xi\\
&\leq C^{2(n-1)}
\|\sigma_j\|_{H^t}^2
<\infty,
\end{aligned}
\]
Hence, $\eta_j\in H^{t+\delta}(\mathbb R).$ Although \(\eta_j\) has the desired Sobolev regularity, we only know that it is dominated by \(\nu^{*n}\), rather than by \(\nu\) itself.
Since \(\eta_j\leq\nu^{*n}\), we have
$
\eta_j(\{-E\})=0.
$
As \(\eta_j\) is nonzero, we can therefore choose a function \(\chi_j\in C_c^\infty(\mathbb R)\), with \(0\leq\chi_j\leq1\), whose support is contained in one of the two connected components of \(\mathbb R\setminus\{-E\}\), and such that $\int_{\mathbb R}\chi_j(u)\,d\eta_j(u)>0.$
We now define the nonzero positive measure $\sigma_{j+1}:=b\,(g_E)_*(\chi_j\eta_j)$.
Notice that by \(0\leq\chi_j\leq1\) and \eqref{eq:ineq} we have
\begin{equation*}
\sigma_{j+1}
\leq b\,(g_E)_*(\eta_j)
\leq b\,(g_E)_*(\nu^{*n})
\leq\nu.
\end{equation*}
Multiplication by a smooth compactly supported function and
smooth changes of coordinates preserve Sobolev regularity
(see \cite[Proposition 3.13 and Theorem 3.23]{folland1983}).
Since \(g_E\) is a smooth diffeomorphism on a neighborhood
of \(\operatorname{supp}\chi_j\), we obtain
\[
\sigma_{j+1}\in H^{t+\delta}(\R)
=H^{-1+(j+1)\delta}(\R),
\]
which completes the induction. 
After \(L\) iterations, by our choice of $\delta$, we obtain a nonzero positive measure \(\sigma_L\leq\nu\) such that $\sigma_L
\in H^1(\mathbb R)$. We then have \(\widehat{\sigma_L}\in L^1(\mathbb R)\), as a consequence of
\[
\begin{aligned}
\int_{\mathbb R}
|\widehat{\sigma_L}(\xi)|\,d\xi
\leq
\left(
\int_{\mathbb R}(1+|\xi|)^{-2}\,d\xi
\right)^{1/2}
\|\sigma_L\|_{H^1}
<\infty.
\end{aligned}
\]
Finally, by Fourier inversion, 
\[
\sigma_L=a(x)\,dx, \qquad a(x)=\frac{1}{2\pi}
\int_{\mathbb R}e^{i\xi x}
\widehat{\sigma_L}(\xi)\,d\xi
\]
where $a$ is bounded, uniformly continuous, \(a\geq0\), and \(a\not\equiv0\). Since \(\sigma_L\leq\nu\), we obtain $\nu\geq a(x)\,dx$, concluding the proof.
\end{proof}

\section{Proof of Theorem \ref{thm:gw}}
\label{sec:averaging}

To establish positivity of the absolutely continuous
density of $\bar\mu$, we use the method of spectral averaging for
rank-one perturbations
(see, e.g., \cite{CombesHislopMourre1996, SimonWolff1986}).
The idea is to perturb the adjacency operator $A$ and average
the corresponding spectral measures over the perturbation
parameter. This averaging has a regularizing
effect, yielding absolutely continuous measures.
As the averaging interval shrinks to zero, we show that the resulting
measures converge weakly to $\bar\mu$ and thus that it has an abosulutely continuous component.

Let $P_o$ denote the orthogonal projection
onto $\operatorname{span}\{\delta_o\}$.
For $\tau\in\mathbb R$, set
\[
    A^{(\tau)}=A+\tau P_o,
\]
and denote by $\mu_T^{(\tau)}$ its
spectral measure at the root.
The perturbation corresponds to adding
an on-site potential $\tau$ at the root. For $h>0$, define the average
spectral measure
\begin{equation}\label{eq:perturbed-average}
    \bar\mu_h
    :=\frac{1}{2h}\int_{-h}^h
    \mathbb E[\mu_T^{(\tau)}]\,d\tau.
\end{equation}

\begin{lemma}[Spectral averaging and removal of the perturbation]
\label{lem:spectral-averaging}
For the probability measures $(\bar\mu_h)_{h>0}$,
the following hold:
\begin{enumerate}
    \item $\bar\mu_h$ is absolutely continuous
    with respect to Lebesgue measure.

    \item $\bar\mu_h\rightharpoonup\bar\mu$  weakly
    as $h\downarrow0$.
\end{enumerate}
\end{lemma}

\begin{proof}
\textit{Spectral averaging.} The rank-one spectral averaging identity
(see, e.g., \cite[Theorem 11.3]{Simon2022})
gives, for every Borel set $B\subseteq\mathbb R$,
\[
    \int_{\mathbb R}
    \mu_T^{(\tau)}(B)\,d\tau
    =\operatorname{Leb}(B).
\]
where $\operatorname{Leb}$ denotes
Lebesgue measure on $\mathbb R$. Consequently,
\[
\begin{aligned}
    \bar\mu_h(B)
    =\frac{1}{2h}\,
      \mathbb E\left[
      \int_{-h}^h\mu_T^{(\tau)}(B)\,d\tau
      \right]\leq \frac{\operatorname{Leb}(B)}{2h}.
\end{aligned}
\]
Thus $\bar\mu_h$ is absolutely continuous.

\par\smallskip
\noindent\textit{Removal of the perturbation.}
Throughout this argument, $\|\cdot\|$
denotes the operator norm.
Since $P_o$ is an orthogonal projection, we have $\|A^{(\tau)}-A\|=|\tau|\|P_o\|=|\tau|$.
Thus, for every $z\in\mathbb C_+$, using the
resolvent identity we have
\[
    \left\|
    (A^{(\tau)}-z)^{-1}
    -(A-z)^{-1}
    \right\|
    \leq
    \frac{|\tau|}{(\operatorname{Im}z)^2}
    \longrightarrow0,
    \qquad \tau\to0.
\]
Hence, $A^{(\tau)}\to A$ in the
norm-resolvent sense as $\tau\to0$.
It follows from
\cite[Theorem VIII.20(a)]{ReedSimon1980}
that, for every continuous function
vanishing at infinity
$f\in C_0(\mathbb R)$, we have
\[
    \|f(A^{(\tau)})-f(A)\|
    \longrightarrow0.
\]
Thus, by the spectral theorem, $\mu_T^{(\tau)}$ converges vaguely
to $\mu_T$ as $\tau\to0$.

We now transfer this convergence to the
averaged measures. By the definition of
$\bar\mu_h$ and the change of variables
$\tau=ht$,
\[
\begin{aligned}
    \int_{\mathbb R}f(E)\,d\bar\mu_h(E)
    &=\frac12\int_{-1}^1
    \mathbb E\left[
    \int_{\mathbb R}f(E)\,
    d\mu_T^{(ht)}(E)
    \right]dt.
\end{aligned}
\]
Since $\mu_T^{(ht)}$ is a probability measure
and $f$ is bounded, we have $\left|\int_{\mathbb R}f(E)\,d\mu_T^{(ht)}(E) \right|<\infty$.
Together with the vague convergence
established above, we thus have
\[
\begin{aligned}
    \lim_{h\downarrow0}
    \int_{\mathbb R}f(E)\,d\bar\mu_h(E)
    =\mathbb E\left[
    \int_{\mathbb R}f(E)\,d\mu_T(E)
    \right]
    =\int_{\mathbb R}f(E)\,d\bar\mu(E),
\end{aligned}
\]
concluding the proof.
\end{proof}

Weak convergence of absolutely continuous
measures does not, in general, preserve
absolute continuity.
However, we show that, in our setting,
the absolutely continuous densities
of $\bar{\mu}_h$ admit a
strictly positive lower bound that
survives in the limit $h\downarrow0$.

\begin{lemma}[Positive density in the real alternative]
\label{lem:real-alternative-positivity}
Let $\rho_h$ and $\rho$ denote the densities
of $\bar\mu_h$ and $\bar\mu_{\mathrm{ac}}$,
respectively. Then,
\begin{equation*}
    \rho(E)\geq
    \liminf_{j\to\infty}\rho_{1/j}(E)>0
\end{equation*}
for almost every good energy $E\in \mathcal{E}\cap I_p$
in the real alternative.
\end{lemma}

\begin{proof}
\noindent\textit{Step 1: A lower bound for the
perturbed densities.}
Fix $h>0$.
Recall the Stieltjes transform $s_T(z)$
of $\mu_T$ defined in
\eqref{eq:Stieltjes_transform}, and set
\[
    Y_T(z):=-\frac{1}{s_T(z)}
    =z+\sum_{i=1}^{N}s_{T_i}(z),
    \qquad z\in\mathbb C_+.
\]
By the rank-one resolvent identity,
the Stieltjes transform of
$\mu_T^{(\tau)}$ satisfies
\[
    s_T^{(\tau)}(z)
    =s_T(z)-\tau s_T(z)s_T^{(\tau)}(z).
\]
Solving for $s_T^{(\tau)}(z)$, we obtain
\begin{equation*}
    s_T^{(\tau)}(z)
    =\frac{s_T(z)}{1+\tau s_T(z)}
    =\frac{1}{\tau-Y_T(z)}.
\end{equation*}
Write $Y_T(E+i\eta)=u+iv$, with $v>0$, where $u$ and $v$ depend on $\eta$.
Then,
\[
    \operatorname{Im}s_T^{(\tau)}(E+i\eta)
    =
    \frac{v}{(\tau-u)^2+v^2}.
\]
Since $\bar\mu_h$ is absolutely continuous
by Lemma~\ref{lem:spectral-averaging},
for almost every $E\in\mathbb R$, we have
\[
    \rho_h(E)
    =\lim_{\eta\downarrow0}
    \frac{1}{2\pi h}
    \mathbb E\left[
    \int_{-h}^h
    \frac{v}{(\tau-u)^2+v^2}
    \,d\tau
    \right].
\]
Now fix a good energy $E$ in the real
alternative for which this formula holds.
Then,
\[
    Y_T(E+i\eta)\longrightarrow
    Y_T(E+i0)\in\mathbb R
\]
almost surely as $\eta\downarrow0$.
Hence $u\to Y_T(E+i0)$ and $v\to0^+$.
As $\eta\downarrow0$, on the event $B:=\{|Y_T(E+i0)|<h\}$, we thus have
\[
\begin{aligned}
\int_{-h}^h
\frac{v}{(\tau-u)^2+v^2}\,d\tau
=
\arctan\left(\frac{h-u}{v}\right)
-
\arctan\left(\frac{-h-u}{v}\right)
\longrightarrow\pi.
\end{aligned}
\]
Since the integral is nonnegative
also outside $B_h$, we obtain
\[
    \liminf_{\eta\downarrow0}
    \int_{-h}^h
    \frac{v}{(\tau-u)^2+v^2}\,d\tau
    \geq \pi\,\mathbf 1_{B_h}
\]
almost surely.
Fatou's lemma therefore yields
\begin{equation}\label{eq:perturbed-density-bound}
\begin{aligned}
\rho_h(E)
&\geq\frac{1}{2\pi h}
\mathbb E\left[
\liminf_{\eta\downarrow0}
\int_{-h}^h
\frac{v}{(\tau-u)^2+v^2}\,d\tau
\right]\\
&\geq\frac{1}{2\pi h}
\mathbb E[\pi\,\mathbf 1_{B_h}]=\frac{\mathbb P(|Y_T(E+i0)|<h)}{2h}.
\end{aligned}
\end{equation}

\par\smallskip
\noindent\textit{Step 2: Positivity of the lower bound.}
Choose an integer $n\geq2$ with $p_n>0$,
which exists since $c>1$.
Conditional on the event $A_n$ defined in
\eqref{eq:event_n_children} we have
\[
    Y_T(E+i0)
    \overset{d}{=}
    E+W_1+\cdots+W_n,
\]
where $W_1,\ldots,W_n$ are independent
with law $\nu$.
Let $a$ be as in Lemma~\ref{lem:ac-minorant} and set $k_n:=a*\nu^{*(n-1)}$.
By monotonicity of convolution,
\[
    \nu^{*n}\geq k_n(x)\,dx.
\]
Since $a$ is bounded and uniformly continuous, so is
$k_n$. Moreover, $a$ is continuous, nonnegative and
not identically zero, so there exist a nonempty open
interval $U$ and $\varepsilon>0$ such that
$a\geq\varepsilon$ on $U$. Since $\nu$ has full support
by Lemma~\ref{lem:full_support}, its convolution power
$\nu^{*(n-1)}$ also has full support. Thus, for every
$x\in\R$,
\[
    k_n(x)=\int_\R a(x-y)\,d\nu^{*(n-1)}(y)
    \geq\varepsilon\,\nu^{*(n-1)}(x-U)>0.
\]
Hence, for every $h>0$, we have
\begin{align*}
    \mathbb P(|Y_T(E+i0)|<h)
    &\geq
    \mathbb P(A_n)\,
    \mathbb P(|Y_T(E+i0)|<h\mid A_n)\\
    &=p_ns^n\,
    \nu^{*n}((-h-E,h-E))\\
    &\geq p_ns^n
    \int_{-h}^h k_n(y-E)\,dy.
\end{align*}
Dividing by $2h$, in the limit $h\downarrow0$ we obtain
\begin{equation}\label{eq:positive-small-ball-limit}
\begin{aligned}
    \liminf_{h\downarrow0}
    \frac{\mathbb P(|Y_T(E+i0)|<h)}{2h}\geq p_ns^n
    \lim_{h\downarrow0}
    \frac{1}{2h}
    \int_{-h}^h k_n(y-E)\,dy=p_ns^n k_n(-E)>0.
\end{aligned}
\end{equation}

For each $j\geq1$,
\eqref{eq:perturbed-density-bound} holds
almost everywhere with $h=1/j$.
Together with
\eqref{eq:positive-small-ball-limit},
this yields, for almost every good energy
$E$ in the real alternative,
\begin{equation}\label{eq:positive-liminf-rhoh}
    \liminf_{j\to\infty}\rho_{1/j}(E)>0.
\end{equation}

\par\smallskip
\noindent\textit{Step 3: Passing the lower bound to the limit.}
Set $\ell(E):=\liminf_{j\to\infty} \rho_{1/j}(E)$.
For every nonnegative $\varphi\in C_c(\mathbb R)$,
Fatou's lemma and the weak convergence
established in Lemma~\ref{lem:spectral-averaging}
give
\[
\begin{aligned}
    \int_{\mathbb R}\varphi(E)\ell(E)\,dE
    &\leq
    \liminf_{j\to\infty}
    \int_{\mathbb R}
    \varphi(E)\rho_{1/j}(E)\,dE\\
    &=
    \liminf_{j\to\infty}
    \int_{\mathbb R}
    \varphi(E)\,d\bar\mu_{1/j}(E)\\
    &=
    \int_{\mathbb R}
    \varphi(E)\,d\bar\mu(E).
\end{aligned}
\]
By the Riesz representation theorem
(see \cite[Theorem 7.2, (7.3)]{Folland1999}),
it follows that
\[
    \bar\mu(dE)\geq\ell(E)\,dE.
\]
Taking absolutely continuous parts, we obtain $\rho(E)\geq\ell(E)$, for a.e.~$E$.
\end{proof}

\subsection*{AI statement}
The authors began discussing the problem behind Theorem \ref{thm:gw} in September 2026. After several back and forth with GPT-Astra 6.1, a first sketch of the proof was created. The authors rewrote entirely the argument, simplifying ample parts of the proof.

\subsection*{Acknowledgements} The research of G.C. is supported by the Italian Ministry of University and Research (MUR) - Fondo Italiano per la Scienza (FIS3) - 2024 Call (FIS-2024-07468), project UBLOCO, CUP F53C25000940001. Additionally, G.C. thanks UMI (Unione Matematica Italiana), INdAM (Istituto Nazionale di Alta Matematica “Francesco Severi”), and the group GNFM. G.C. and M.S. were partially supported by the MUR Excellence Department Project MatMod@TOV awarded to the Department of Mathematics, University of Rome Tor Vergata, CUP E83C23000330006. M.S. also thanks UMI (Unione Matematica Italiana) and the INdAM group GNAMPA. E.B. thanks Luca Avena and Elia Bisi for sparking her interest in the spectral theory of random graphs. We thank Charles Bordenave for useful feedback and for drawing our attention to \cite{BourgainGamburd2012}. 

\printbibliography
\end{document}